\documentclass[11pt]{amsart}
\usepackage[T1]{fontenc}
\usepackage[english]{babel}

\usepackage{kpfonts}

\usepackage{amsmath,amssymb,amsthm, enumitem,xspace}
\usepackage{comment}
\usepackage{accents}
\usepackage[colorlinks=true,citecolor=blue,linkcolor=blue]{hyperref}
\usepackage{cleveref}% Has to be loaded after hyperref
\usepackage{mathrsfs}

\newtheorem{thm}{Theorem}[section]

\newtheorem{ithm}{Theorem}

\newtheorem*{iprob*}{Problem}

\newtheorem{ithmbis}{Theorem}
\theoremstyle{definition}

\newtheorem{rem}[thm]{Remark}
\newtheorem*{rem*}{Remark}

\newcommand*{\sM}{\mathscr{M}}

\newcommand*{\ZZ}{\mathbf{Z}}

\newcommand*{\RR}{\mathbf{R}}
\newcommand*{\NN}{\mathbf{N}}
\newcommand*{\HH}{\mathbf{H}}

\newcommand*{\hb}{\mathrm{H}_{\mathrm{b}}}

\newcommand*{\hcb}{\mathrm{H}_{\mathrm{cb}}}

\newcommand*{\hh}{\mathrm{H}}
\newcommand*{\cd}{\mathrm{cd}}
\newcommand*{\cdb}{\mathrm{cd}_{\mathrm{b}}}
\newcommand*{\one}{\boldsymbol{1}}
\newcommand*{\se}{\subseteq}
\newcommand*{\inv}{^{-1}}

\newcommand*{\lra}{\longrightarrow}

\newcommand*{\Isom}{{\rm Isom}^+}

\usepackage{xcolor}

\title[Johnson dimension and bounded cohomology of free groups]{Johnson's dimension problem, bounded cohomology\\ of free groups, and a convex splitting}
\author{Nicolas Monod and Zixiang Zhou}
\address{EPFL, Switzerland}
\email{nicolas.monod@epfl.ch, zixiang.zhou@epfl.ch}

\begin{document}

\begin{abstract}
We prove that every group extension splits if we enlarge groups to their universal compact convex hull. This enables us to answer Johnson's 1972 question about the cohomological dimension of convolution algebras and to settle the long-standing problem of computing the bounded cohomology of free groups.
\end{abstract}

\makeatletter
\@namedef{subjclassname@2020}{\textup{2020} Mathematics Subject Classification}
\makeatother
\subjclass[2020]{Primary 20J06; Secondary 46M18}
%\subjclass[2020]{Primary ?; Secondary ?, ?}

\maketitle
%\thispagestyle{empty}

%\setcounter{tocdepth}{1}
%\tableofcontents
%\newpage

\section{Introduction}%%%%%%%%%%%%%%%%%%%%%%%%%%%%%%%%%%%%%%%%%%%%%%%%%%%%%%%%%%%%%%%%%%
%%%%%%%%%%%%%%%%%%%%%%%%%%%%%%%%%%%%%%%%%%%%%%%%%%%%%%%%%%%%%%%%%%%%%%%%%%%%%%%%%%%%
The \textbf{real cohomological dimension} $\cd_\RR(G)$ of a group $G$ coincides in many cases with its geometric dimension, but it is  a more robust invariant. For instance,
\begin{align*}
\cd_\RR(G)=0 \kern3mm &\Longleftrightarrow \kern3mm G \text{ finite,}
\intertext{see \cite[Prop.~4.12(a)]{Bieri}. One step up, the characterization of groups $G$ with $\cd_\RR(G)=1$ is a classical result of Dunwoody \cite{Dunwoody} extending work of Stallings--Swan \cite{Stallings68, Swan69}. % Namely, it is equivalent to $G$ being the fundamental group of an infinite graph of finite groups.
In particular, for \emph{finitely generated} $G$,}
\cd_\RR(G)=1 \kern3mm &\Longleftrightarrow \kern3mm G \text{ infinite and virtually free.}
\end{align*}
The definition of $\cd_\RR(G)$ extends naturally to the context of algebra cohomology, since the cohomology of $G$ is identical with the cohomology of the group algebra $\RR[G]$.

The latter has a canonical completion, the convolution Banach algebra $\ell^1(G)$. Johnson \cite{Johnson} has established the theory of Banach algebra cohomology, which has a more analytic flavour and is most naturally expressed in terms of dual Banach modules. We shall prove below that the corresponding dimension is surprisingly restricted.

According to Johnson \cite[\S2]{Johnson}, the cohomology of $\ell^1(G)$ coincides precisely with the \textbf{bounded cohomology} $\hb^n(G, \cdot)$ of $G$, a theory developed greatly by Gromov \cite{Gromov}. Thus the Johnson dimension can be written
\begin{equation*}
\cdb(G) = \sup\Big\{ n\geq 0 : \exists V \text{ with } \hb^n(G, V^*)\neq 0\Big\},
\end{equation*}
where $V$ ranges over all Banach spaces with an isometric $G$-representation, and $V^*$ is the dual of $V$.

\medskip
The analogue of the above characterization of finite groups is Johnson's amenability theorem:
\begin{equation*}
\cdb(G)=0 \kern3mm \Longleftrightarrow \kern3mm G \text{ amenable,}
\end{equation*}
see \cite[Thm.~2.5]{Johnson}. However, until now, no description of higher dimensions was known. This problem was first considered by Johnson himself \cite[\S10.1, \S10.10]{Johnson}. Effros and Kishimoto wrote \cite[p.~258]{Effros-Kishimoto}:

\begin{flushright}
\begin{minipage}[t]{0.9\linewidth}\itshape\small
``The problem of `higher cohomological dimension' remains one of the most intriguing unanswered questions in functional analysis. It is unknown whether there exist non-amenable groups (resp., Banach algebras, von Neumann algebras) $\Omega$ such that $\hh^2(\Omega, V^*)=0$ for all dual modules $V^*$''.
\end{minipage}
\end{flushright}

\medskip
The above definitions and questions can all be considered in the more general setting of a locally compact group $G$ with convolution algebra $L^1(G)$. Then $\hb^n(G, \cdot)$ is called the \emph{continuous} bounded cohomology, sometimes denoted by $\hcb^n$ for emphasis.% The Banach modules $V$, in this context, are endowed with a \emph{continuous} isometric $G$-representation.

Our first result is a complete determination of the dimension $\cdb(G)$.

\begin{ithm}\label{thm:dim}
Let $G$ be a locally compact group. Then either $G$ is amenable, or for every $n$ there is a Banach $G$-module $V$ with $\hb^n(G, V^*)\neq 0$.

In particular, only the values $\cdb(G)=0$ and $\cdb(G)=+\infty$ can occur.
\end{ithm}
In other words, in response to the above questions of Johnson and Effros--Kishimoto, the Banach algebra $L^1(G)$ can only have cohomological dimension $0$ or $+\infty$.

\medskip
The fact that the dimensions $1,2$ are excluded was already known. Indeed, using measurable group theory and the Gaboriau--Lyons theorem \cite{Gaboriau-Lyons}, it was proved in \cite[\S5.4]{MonodICM} that any non-amenable discrete $G$ satisfies $\cdb(G) \geq \cdb(F_2)$, where $F_2$ is a rank~$2$ free group; then \cite[Cor.~5.10]{MonodICM} deduced $\cdb(G)\neq 1,2$. This ``measurable induction'' technique was later generalized to the locally compact setting in \cite[\S5]{Gheysens-Monod}.

Applying this method, we deduce Theorem~\ref{thm:dim} from the following result.

\begin{ithm}\label{thm:F}
Let $F$ be a non-abelian free group. Then $\hb^n(F, \RR)$ is non-trivial, and in fact infinite-dimensional, for every $n\geq 2$.
\end{ithm}

Until now, it remained a persistent source of frustration that for groups as simple as $F_2$, the bounded cohomology was only known up to degree $n=3$. Moreover, the non-triviality for $n=3$ was established with beautiful and deep methods of metric geometry (see the last sentence in \cite[\S3.0]{Gromov} or \cite{Soma97}). As for $n=2$, a great variety of different proofs have been discovered; the earliest one is combinatorial and was already given by Johnson \cite[Prop.~2.8]{Johnson}. 

Since the bounded cohomology of free groups remained unknown for every $n\geq 4$, attempts to gain any insight into the case $n=4$ have led to a number of investigations of the \emph{cup product}
\begin{equation*}
\hb^2(F_2, \RR) \times \hb^2(F_2, \RR) \lra \hb^4(F_2, \RR),
\end{equation*}
but all results obtained thus far established the vanishing of some of these products \cite{Amontova-Bucher,Bucher-Monod_cup,Heuer}. In contrast, we prove the following.

\begin{ithm}\label{thm:cup}
There exists classes $\omega\in \hb^2(F_2, \RR)$ such that the $n$-fold cup product $\omega^n$ in $\hb^{2 n}(F_2, \RR)$ is non-trivial for all $n\geq 1$.
\end{ithm}

In fact we shall prove that there are infinitely many independent such classes $\omega$, see Theorem~\ref{thm:cup2} for a precise statement.

\begin{rem*}
The measurable induction from \cite[\S5.4]{MonodICM} mentioned above allows us to deduce Theorem~\ref{thm:dim} from either Theorem~\ref{thm:F} or Theorem~\ref{thm:cup}. The fact that Theorem~\ref{thm:cup} provides even dimensions only is remediable through dimension shifting \cite[\S1.a]{Johnson}, \cite[\S10.3]{Monod}.
\end{rem*}

Our results for free groups will follow, in turn, from a completely general splitting theorem that seems to have no analogue in ordinary cohomology.

\begin{ithm}\label{thm:split}
Let $G$ be a group, $N\lhd G$ a normal subgroup and $Q=G/N$ the quotient. Then the inflation map
\begin{equation*}
\hb^n(Q, \RR) \lra \hb^n(G, \RR)
\end{equation*}
is split injective in every degree $n$.
\end{ithm}

This result will be deduced from the fact that \emph{the group extension itself} splits, in a sense, after enlarging $G$ to a semigroup obtained as its universal compact convex hull; see Theorem~\ref{thm:split-convex} below. 

\medskip
Gromov \cite{Gromov} showed that bounded cohomology is a powerful tool across geometry, topology, group theory and dynamics. The array of applications that have been discovered since then rely most often on two aspects:

\begin{enumerate}[label=\normalfont(\arabic*)]
\item The tension between cohomological vanishing results for certain groups and non-trivial invariants;\label{aspect:0-1}
\item The numerical invariants gained from the fact that bounded classes have a (semi-)norm, leading to Milnor--Wood inequalities, simplicial volume, etc.\label{aspect:norm}
\end{enumerate}

For~\ref{aspect:0-1}, Theorem~\ref{thm:split} obviously increases the strength and potential applications of known vanishing results.

For~\ref{aspect:norm}, it seems valuable to give the following metric variant of the algebraic statement of Theorem~\ref{thm:split}:

\addtocounter{ithmbis}{\value{ithm}}
\addtocounter{ithmbis}{-1}
\begin{ithmbis}\label{thm:split2}
Let $G$ be a group, $N\lhd G$ a normal subgroup and $Q=G/N$ the quotient. Then for every $n$ the inflation map
\begin{equation*}
\hb^n(Q, \RR) \lra \hb^n(G, \RR)
\end{equation*}
is an isometric embedding for the Gromov seminorm.
\end{ithmbis}

\section{Convex compact splitting}%%%%%%%%%%%%%%%%%%%%%%%%%%%%%%%%%%%%%%%%%%%%%%%%%%%%%%%%%%%%%%%%%%
%%%%%%%%%%%%%%%%%%%%%%%%%%%%%%%%%%%%%%%%%%%%%%%%%%%%%%%%%%%%%%%%%%%%%%%%%%%%%%%%%%%%
We begin by recalling a few definitions and facts about means and products of means. Recall that a \textbf{mean} $\mu$ on a set $X$ refers to a finitely additive probability measure on $X$, or equivalently a state (=normalized positive linear functional) on $\ell^\infty(X)$. This defines a convex set $\sM(X)$, which is compact in the weak-* topology. Moreover, if $Y\se X$ is a subset, then there is a canonical identification of $\sM(Y)$ with the collection of those $\mu\in\sM(X)$ satisfying $\mu(Y)=1$. We routinely consider $X$ as a subset of $\sM(X)$ by identifying $x\in X$ with the Dirac mass at $x$, abusively also denoted by $x$. Given $\mu\in\sM(X)$ and a bounded function $f\colon X\to\RR$, it is occasionally convenient to write $\int f(x) d\mu(x)$ for $\mu(f)$.

\medskip
More conceptually, $\sM(X)$ is the universal object for pairs $(f, K)$ consisting of a map $f\colon X\to K$ with $K$ ranging in the category of convex compact spaces (in some ambient locally convex Hausdorff topological vector space) with continuous affine maps. This is straightforward to verify, but it can also be deduced from the following two better-known facts: (1)~$\sM(X)$ is canonically identified with the simplex of probability (Radon) measures on the Stone--\v{C}ech  compactification $\beta X$ of $X$; (2)~$\beta X$ enjoys the same universal property as above, but with targets in the category of  compact Hausdorff spaces.

\medskip
For a group $G$, the multiplication map $G\times G \to G$ can be extended to an associative multiplication on $\sM(G)$ as follows. Given $\mu, \nu\in\sM(G)$, define $\mu*\nu$ by the assignment
%\begin{equation*}
%(\mu * \nu) (f) = \mu\Big(x\mapsto \nu \big(y\mapsto f(x y) \big) \Big) \kern3mm \forall f\in \ell^\infty(G).
%\end{equation*}
\begin{equation}\label{eq:convol}
(\mu * \nu) (f) = \int \left( \int f(x y) \  d\nu(y) \right) d\mu(x) \kern3mm \forall f\in \ell^\infty(G).
\end{equation}
This is the \textbf{first Arens product} introduced (without that name) by Arens in \cite{Arens51}. In fact, Arens considers any normed algebra $A$ and shows that the above duality pairing gives a well-defined associative algebra structure to the bidual $A^{**}$. A second Arens product is defined by reversing the order of ``integration''; there is no Fubini theorem for finitely additive measures: it is well-known is easy to check that even $\sM(\ZZ)$ is non-commutative.

Thus $\sM(G)$ is a compact semigroup whose multiplication is affine in each variable. Moreover, the definition shows that for each given $\nu$, the product $(\mu, \nu)\mapsto \mu*\nu$ is continuous in $\mu$. For that reason, $\sM(G)$ is referred to as a \textbf{right semitopological semigroup}. If a right semitopological semigroup is additionally a convex compact set for which the multiplication is affine in each variable, such as in our situation with  $\sM(G)$, then it is called a \textbf{convex compact right semitopological semigroup}. 

\medskip
The \textbf{Ellis Lemma} \cite[Lem.~1]{Ellis58} states that every compact right semitopological semigroup $S$ admits idempotents, and moreover admits idempotents that are minimal for the usual order on idempotents: namely, one defines $p\leq q$ if $p q= q p = p$. Moreover, when $p$ is a minimal idempotent, $p S p$ is a group (with identity $p$); see \cite[Lem.~2]{Ellis60}, or see \cite[Thm.~2.9]{Hindman-Strauss} for the textbook treatment.

If in addition $S$ is a convex compact right semitopological semigroup, then every minimal idempotent $p\in S$ satisfies $p S p = \{p\}$; see \cite[Thm.~3.6]{Marrakchi}. This statement is closely related to a much earlier result \cite[Thm.~II.4.3]{BJM}, see \cite[Rem.~5]{Sinclair}. 

\medskip
For the reader's convenience, we provide a short proof of the statement $p S p = \{p\}$. Given $pxp\in p S p$, we recall that the \emph{right} multiplication by $pxp$ on $Sp$ is continuous; therefore, by Markov--Kakutani, it fixes a point $yp\in Sp$. It follows that $pxp$ also fixes $pyp$. In a group, the only element fixing a point is the identity, so that $pxp=p$ holds as announced.

\medskip
Now we state our claim that every group extension splits in this wider context:

\begin{thm}\label{thm:split-convex}
Let $G$ be a group, $N\lhd G$ a normal subgroup and
\begin{equation*}
\pi\colon G \lra Q=G/N
\end{equation*}
the quotient map. 

Then there is a semigroup homomorphism $\sigma\colon Q \to \sM(G)$ such that $\pi \sigma$ is the identity on $Q$.
\end{thm}

\begin{proof}
We choose once and for all a minimal idempotent $p$ in $\sM(N)$; as recalled above, we have $p*\sM(N)* p = \{p\}$. Given any coset $g N$, we consider $\sM(g N)$ as a subset of $\sM(G)$. Our first claim is
\begin{equation}\label{eq:cost-product}
\sM(g N) * \sM(g' N) \se \sM(g g' N) \kern3mm \forall g, g'\in G.
\end{equation}
That is, we need to show $(\mu*\mu')(g g' N)=1$ for all $\mu\in\sM(g N)$, $\mu'\in\sM(g' N)$. To see this,  fix $x\in g N$. We have
\begin{equation*}
\int \one_{g g' N}(x y) \ d\mu'(y) = 1
\end{equation*}
because, by $\mu'\in\sM(g' N)$, this average can be restricted to $y\in g' N$, in which case $x y\in g g' N$. Therefore, using $\mu\in\sM(g N)$, the definition of the Arens product implies
\begin{equation*}
(\mu*\mu')(\one_{g g' N}) = \int \left(\int \one_{g g' N}(x y) \ d\mu'(y) \right) d\mu(x) = 1
\end{equation*}
as claimed.

Using associativity and $p*p=p \in\sM(N)$, this claim implies
\begin{multline}\label{eq:contain}
(p*\sM(g N)*p) * (p*\sM(g' N)*p) \\
\se p*(\sM(g N)*\sM(N)*\sM(g' N))*p \\
\se p*\sM(g g' N)*p.
\end{multline}
We next claim that $p*\sM(g N)*p$ consists of only one element, which is then necessarily $p*g*p$. Indeed, let $u, u'\in p*\sM(g N)*p$ and consider the element $v=p*g\inv*p$ of $p*\sM(g\inv N)*p$. Using~\eqref{eq:contain} we have
\begin{equation*}
u*v \in p*\sM(N)*p = \{p\},
\end{equation*}
so that $u*v =p$. Likewise, $v*u'=p$. Therefore,
\begin{equation*}
u = u * p = u * v*u' = p *u' = u'
\end{equation*}
as claimed.

In other words, the map $\sigma\colon Q\to \sM(G)$ is indeed well-defined by $\sigma(g N)= p*g*p$ regardless of the choice of $g$ within its $N$-coset.

Moreover, this map is a homomorphism of semigroups because of~\eqref{eq:contain}. Finally, the natural quotient map $\sM(G)\to \sM(Q)$ sends $p*g*p$ to the point-mass at the coset $g N$ in $Q$, simply because that point-mass is the only possible mean on the singleton $\{g N\}$. In that sense, we have obtained a sort of lifting for the quotient map $G\to Q$, at the cost of replacing the groups by their semigroups of means.
\end{proof}

We recall one last general fact for means on an arbitrary set $X$. Namely, given the dual $V^*$ of some Banach space $V$, any mean $\mu\in\sM(X)$ can be extended to  ``vectorial average'', that is, to a linear map
\begin{equation*}
\mu_{V^*} \colon \ell^\infty(X, V^*) \lra V^*
\end{equation*}
defined for $f\in \ell^\infty(X, V^*)$ by the assignment
\begin{equation}\label{eq:vectorial}
\forall v\in V: \kern3mm \big(\mu_{V^*}(f)\big)(v) = \int \big(f(x)\big)(v) \  d\mu(x).
\end{equation}
If we consider $\mu$ as a bone fide probability measure on $\beta X$, this is the usual weak-* vectorial integration. Note in particular that $\mu_{V^*}$ \textbf{preserves constants} in the sense that for $w\in V^*$ we have $\mu_{V^*}(w\one_X) = w$. The definition of this vectorial average is natural in the sense that if $\alpha\colon V_1\to V_2$ is a continuous linear map, with dual $\alpha^*\colon V_2^*\to V_1^*$, then~\eqref{eq:vectorial} implies
\begin{equation}\label{eq:vectorial-natural}
\mu_{V_1^*}(\alpha^*\circ f) = \alpha^* \mu_{V_2^*}(f) \kern3mm \forall f\in \ell^\infty(X, V_2^*).
\end{equation}

\section{Deflation}%%%%%%%%%%%%%%%%%%%%%%%%%%%%%%%%%%%%%%%%%%%%%%%%%%%%%%%%%%%%%%%%%%
%%%%%%%%%%%%%%%%%%%%%%%%%%%%%%%%%%%%%%%%%%%%%%%%%%%%%%%%%%%%%%%%%%%%%%%%%%%%%%%%%%%%
We prove Theorem~\ref{thm:split} and Theorem~\ref{thm:split2} in a more general version that allows for non-trivial coefficient modules:

\begin{thm}\label{thm:split-V}
Let $G$ be a group, $N\lhd G$ a normal subgroup and $Q=G/N$ the quotient. Then for every Banach $Q$-module $V$ and every $n$, the inflation map
\begin{equation*}
\hb^n(Q, V^*) \lra \hb^n(G, V^*)
\end{equation*}
admits a left inverse of norm one with respect to the Gromov seminorm.
\end{thm}

We call the left inverse $\sigma^*$ constructed in our proof a \textbf{deflation} map. (When off-roading, it is well-known that difficult terrain calls for deflation.) This deflation is not canonical, as it depends on the idempotent $p$ chosen for Theorem~\ref{thm:split-convex}. 

\medskip
To justify that Theorem~\ref{thm:split-V} does indeed contain Theorem~\ref{thm:split2}, we recall that inflation has norm~$\leq 1$, as does any pull-back map. This refers to the operator-norm with respect to the Gromov seminorm on bounded cohomology, which is realized by the inhomogeneous resolution but is a canonical seminorm; see \cite[Thm.~7.3.1]{Monod} or \cite[Thm.~3.6]{Ivanov} for $V=\RR$. Therefore the deflation map witnesses that inflation is actually a $1$-complemented isometric embedding.

\begin{proof}[Proof of Theorem~\ref{thm:split-V}]
We use inhomogeneous bar resolutions to compute bounded cohomology \cite[Prop.~7.4.12]{Monod}. Explicitly, this means that $\hb^n(G, V^*)$ is realized by the cohomology of the complex
\begin{equation*}
0 \lra V^* \lra \ell^\infty(G, V^*) \lra \cdots \lra \ell^\infty(G^n, V^*) \lra \cdots 
\end{equation*}
For $f\in \ell^\infty(G^{n-1}, V^*)$, the differential $\partial=\sum_{i=0}^{n}(-1)^i\partial_i$ is given by
\begin{align*}
&(\partial_0 f)(g_1, \ldots, g_{n}) =g_1 \cdot f(g_2,\cdots,g_n)\\
 &(\partial_j f)(g_1,\cdots,g_n)=  f(g_1, \ldots, g_j g_{j+1}, \ldots, g_{n}),\ 1\leq j\leq n-1 \\
 &(\partial_n f)(g_1,\cdots,g_n)= f(g_1, \ldots, g_{n-1})
\end{align*}
and similarly for $\hb^n(Q, V^*)$. In this model, the inflation map is defined on the cochain level as the pull-back $\pi^*$ through the quotient map $\pi\colon G\to Q$. It is understood that for $0$-cochains $\pi^*$ is the identity map on $V^*$.

We now proceed to define a pull-back $\sigma^*$ through the map $\sigma$ of Theorem~\ref{thm:split-convex}. To keep notation precise, we denote by $\sigma^*_n$ the pull-back on the level of $n$-cochains, as follows. For $n=0$ we start again with the identity map. For $n=1$, $q\in Q$ and $f\in \ell^\infty(G, V^*)$, we take the vectorial average associated to the mean $\sigma(q)$:
\begin{equation*}
(\sigma^*_1 f)(q) = \sigma(q)_{V^*}(f) = \int f(g)\ d\big(\sigma(q)\big)(g).
\end{equation*}
For general $n\geq 2$, we iterate this process: $(\sigma^*_n f)(q_1, \ldots, q_n)$ is obtained by averaging $f$ first over the last variable, with respect to the mean $\sigma(q_n)$, then over the penultimate variable, with respect to $\sigma(q_{n-1})$, and so on until the first variable. Explicitly, given $f\in \ell^\infty(G^n, V^*)$, we define
%\begin{equation*}
%(\sigma^*_n f)(q_1, \ldots, q_n) = \sigma(q_1)\Big(g_1 \mapsto \sigma^*_{n-1}(q_2,\cdots,q_n) \big(f(g_1, \ldots) \big)\Big).
%\end{equation*}
\begin{equation*}
(\sigma^*_n f)(q_1, \ldots, q_n) = \int \Big(\sigma^*_{n-1}(q_2,\cdots,q_n) \big(f(g_1, \ldots) \big)\Big) \  d\big(\sigma(q_1)\big)(g_1),
\end{equation*}
wherein $f(g_1, \ldots)$ denotes the function of $n-1$ variables obtained by currying, i.e. by evaluating the first variable of $f$.

Observe that the order of averaging is the same as our choice of taking the \emph{first} Arens product. Therefore, using that means preserve constants and that $\sigma$ is a semigroup homomorphism, we see that $\sigma^*_n$ is compatible with all summands $\partial_j$ in the differential $\partial$. More explicitly, we verify it. Consider first $0<j<n$, and for brevity shorten each $d\sigma(q)$ to $d_q$.
\begin{align}
(\sigma^*_n \partial_j f)&(q_1,\cdots,q_n)\notag\\
    =&\int\cdots\int   f(g_1,\cdots,g_jg_{j+1}, \cdots, g_n) \ d_{q_n}(g_n)\cdots d_{q_{j+1}}(g_{j+1})d_{q_j}(g_j)\cdots d_{q_1}(g_1)\notag\\
    =&\int\cdots\int   f(g_1,\cdots,k, \cdots, g_n)   \ d_{q_n}(g_n)\cdots d_{q_jq_{j+1}}(k)\cdots d_{q_1}(g_1)\label{eq:d_j}\\
    =&(\partial_j\sigma^*_{n-1}f)(q_1,\cdots,q_n).\notag
\end{align}
Above, the step~\eqref{eq:d_j} is exactly the homomorphism property
\begin{equation*}
\sigma(q_{j}) * \sigma(q_{j+1}) = \sigma(q_j q_{j+1}),
\end{equation*}
recalling the definition~\eqref{eq:convol} for the order of ``integration''.  Next, we consider $j=0$:
\begin{align}
     (\sigma^*_n\partial_0f)(q_1,\cdots,q_n)&=\int \cdots\int g_1\cdot f(g_2,\cdots,g_n) \ d_{q_n}(g_n)\cdots d_{q_1}(g_1)\notag\\
     &=\int g_1 \cdot \sigma^*_{n-1}f(q_2,\cdots,q_n) \ d_{q_1}(g_1)\label{eq:d_0:a}\\
     &=\int q_1 \cdot \sigma^*_{n-1}f(q_2,\cdots,q_n) \ d_{q_1}(g_1)=q_1\cdot \sigma^*_{n-1}f(q_2,\cdots,q_n)\label{eq:d_0:b}\\
     &=(\partial_0\sigma^*_{n-1}f)(q_1,\cdots,q_n).\notag
\end{align}
Here, \eqref{eq:d_0:a} uses the naturality~\eqref{eq:vectorial-natural}, while~\eqref{eq:d_0:b} holds because $g_1$ acts on $V^*$ via its quotient $q_1$ since $V^*$ is a $Q$-module. Finally, the simplest case is $j=n$:
\begin{align*}
     (\sigma^*_n\partial_n f)(q_1,\cdots,q_n)&=
     \int\cdots\int f(g_1,\cdots,g_{n-1})\ d_{q_n}(g_n)\cdots d_{q_1}(g_1)\\
     &=\int\cdots\int f(g_1,\cdots,g_{n-1})\ d_{q_{n-1}}(g_{n-1})\cdots d_{q_1}(g_1)\\
     &=(\partial_n\sigma^*_{n-1}f)(q_1,\cdots,q_n).
\end{align*}
In conclusion, we have constructed a chain map $\sigma^*_n$ which is a left inverse for the inflation $\pi^*$ since $\pi\sigma$ is the identity, and this map is non-expanding by construction. This completes the proof.
\end{proof}

\section{Remaining proofs}%%%%%%%%%%%%%%%%%%%%%%%%%%%%%%%%%%%%%%%%%%%%%%%%%%%%%%%%%%%%%%%%%%
%%%%%%%%%%%%%%%%%%%%%%%%%%%%%%%%%%%%%%%%%%%%%%%%%%%%%%%%%%%%%%%%%%%%%%%%%%%%%%%%%%%%
\begin{proof}[Proof of Theorem~\ref{thm:F}]
We claim that for every $n\geq 2$ there is $r\geq 2$ such that $\hb^n(F_r, \RR)\neq 0$ for the free group $F_r$ of rank $r$ (it is understood that $r$ is finite).

In view of Theorem~\ref{thm:split}, it suffices for this claim to justify that there exists some finitely generated group $\Gamma$ with $\hb^n(\Gamma, \RR)\neq 0$. There are many sources of such groups. For instance, by Borel's theorem \cite[Thm.~A]{Borel63a}, there exists a uniform lattice $\Gamma$ in the orientation-preserving isometry group $G=\Isom(\HH^n)$ of the $n$-dimensional real hyperbolic space $\HH^n$. Being cocompact in a compactly generated group, $\Gamma$ is finitely generated \cite[Prop.~5.C.3]{Cornulier-Harpe_book}.

A theorem of Gromov--Thurston \cite[\S1.2]{Gromov} implies that the volume form of $\HH^n$ defines a non-zero continuous bounded cohomology class for $G$. The restriction to $\Gamma$ is injective because of the transfer provided by integration over $G/\Gamma$, see e.g. \cite[Prop.~8.6.2]{Monod}. Therefore $\hb^n(\Gamma, \RR)$ is non-trivial as desired; the claim is established.

\medskip
It seems unlikely that we can bound $r$ independently of $n$ in the above argument. However, it has been observed before (e.g. \cite{FFLM,Heuer}) that the dimension of the space $\hb^n(F_r, \RR)$ is independent of the finite rank $r \geq 2$. The argument relies on the facts that, given $r,r'\geq 2$, there exists a \emph{hyperbolic embedding} $i\colon F_r \to F_{r'}$ \cite[Thm.~6.14]{DGO}  and that the corresponding restriction map $i^*\colon \hb^n(F_{r'}, \RR) \to \hb^n(F_r, \RR)$ is onto \cite[Cor.~1.2]{FPS}.

Moreover, this independence on $r$ further implies that the dimension of the vector space $\hb^n(F_r, \RR)$ can only be zero or infinite. Indeed, here is an argument we learned from Kastenholz. The free decomposition $F_4=F_2 \star F_2$ induces an injection
\begin{equation*}
\hb^n(F_2, \RR) \oplus \hb^n(F_2, \RR) \lhook\joinrel\longrightarrow \hb^n(F_4, \RR)
\end{equation*}
because of the two corresponding retractions $F_4\to F_2$. Therefore the dimension of $\hb^n(F_4, \RR)$ is at least twice that of $\hb^n(F_2, \RR)$, but they are equal by the previous discussion.

\medskip
At this point we have established that $\hb^n(F_r, \RR)$ has infinite dimension for every $n\geq 2$ and every finite rank $r\geq 2$. In only remains to observe that the same holds for any free group $F$ of infinite rank, because it admits an epimorphism $F\to F_2$ and we can again apply Theorem~\ref{thm:split}. (If $F$ has countable rank, we can alternatively use the fact that the restriction map from $F_2$ to its derived subgroup $F_2'\cong F$ is injective \cite[Prop.~8.6.6]{Monod}.)
\end{proof}

\begin{proof}[Proof of Theorem~\ref{thm:dim}]
Let $G$ be any non-amenable locally compact group and fix $n$. We proceed to find a Banach module $V$ with $\hb^n(G, V^*)\neq 0$. By Johnson's theorem \cite[Thm.~2.5]{Johnson}, we can assume $n\geq 2$.

We first assume $G$ to be second countable. In that setting, it is proved in \cite[Thm.~B]{Gheysens-Monod} that there exists a \textbf{Tychomorphism} from $F_2$ to $G$. This means, by definition, that there exists a standard Lebesgue measure space $(\Sigma, m)$ endowed with a non-singular $G\times F_2$-action such that (1)~the $F_2$-action on $(\Sigma, m)$ admits a measurable fundamental domain $Z$ (of possibly infinite measure); (2)~the $G$-action on $(\Sigma, m)$ is isomorphic to a finite amplification of the left $G$-action on $G$ endowed with a \emph{right} Haar measure. Here a finite amplification refers to taking the direct product with a finite measure space (on which $G$ acts trivially).

This definition generalizes the notion of orbit subequivalence, whose relevance to group theory was first recognized by Gromov \cite[\S4.5.C]{Gromov88}, and \cite[Thm.~B]{Gheysens-Monod} is an extension of the Gaboriau--Lyons theorem \cite{Gaboriau-Lyons}. This construction is the only reason that we make the temporary second countability assumption on $G$, for technical measure-theoretical reasons.

\medskip
The relevance of Tychomorphisms to our setting is that they allow for the definition of a measurable induction in bounded cohomology, as introduced in \cite[Thm.~4.4]{Monod-Shalom2} and \cite[\S5]{MonodICM}. Specifically, there is an \emph{injective} map
\begin{equation*}
\hb^n(F_2, \RR) \lra \hb^n\big(G, L^\infty(Z)\big).
\end{equation*}
Here $L^\infty(Z)$ is a dual $G$-module for the $G$-representation given by the identification $L^\infty(Z) \cong L^\infty(\Sigma)^{F_2}$. The proof of the injectivity of this induction map is identical with the proof given in the special case of $G$ discrete in \cite[\S4.3]{Monod-Shalom2}; we recall the outline:

First, there is a canonical isomorphism
\begin{equation*}
\hb^n\big(F_2, L^\infty(\Sigma)^G\big) \cong \hb^n\big(G, L^\infty(\Sigma)^{F_2}\big)
\end{equation*}
coming from identifying both sides with $\hb^n\big(G\times F_2, L^\infty(\Sigma)\big)$, using that both the $G$- and the $F_2$-action on $\Sigma$ are, individually,  amenable; compare \cite[Prop.~4.6]{Monod-Shalom2}.

Secondly, the inclusion $\RR\to L^\infty(\Sigma)^G \cong L^\infty(\Sigma/G)$ is split as a $F_2$-map, because the $F_2$-action on $\Sigma/G$ preserves a finite measure, see \cite[Rem.~15]{Gheysens-Monod}. Therefore the corresponding map
\begin{equation*}
\hb^n(F_2, \RR) \lra  \hb^n\big(F_2, L^\infty(\Sigma)^G\big)
\end{equation*}
is also split, in particular it is injective. In conclusion, for $G$ second countable, the Tychomorphism induction allows us to deduce Theorem~\ref{thm:dim} from Theorem~\ref{thm:F}.

\medskip
We now remove the assumption that $G$ be second countable. Consider a compact neighbourhood $C$ of the identity in $G$. Then the subgroup $G_1<G$ generated by $C$ is a compactly generated open subgroup. Since the family of all such $G_1$ is a directed family covering $G$, we can choose $C$ such that $G_1$ is non-amenable. Being compactly generated, $G_1$ is $\sigma$-compact. Therefore, it admits a compact normal subgroup $K\lhd G_1$ such that $G_1/K$ is second countable, see \cite[Satz~5]{Kakutani-Kodaira}. Note that $G_1/K$ is still non-amenable. Therefore, by the first step, there is a Banach $G_1/K$-module $V$ such that $\hb^n(G_1/K, V^*)\neq 0$. Since $K$ is compact, the inflation
\begin{equation*}
\hb^n(G_1/K, V^*)\lra \hb^n(G_1, V^*)
\end{equation*}
is injective \cite[8.5.2]{Monod} and thus $\hb^n(G_1, V^*)\neq 0$. (The statement of \cite[8.5.2]{Monod} assumes second countability of both groups, but the proof is elementary and does not need this assumption.) Finally, we note that the induction $G$-module
\begin{equation*}
\ell^\infty(G/G_1, V^*) 
\end{equation*}
as defined in \cite[\S10.1]{Monod} is the dual of $W=\ell^1(G/G_1, V)$. Therefore the induction isomorphism
\begin{equation*}
\hb^n(G_1, V^*) \ \cong \ \hb^n(G, W^*) 
\end{equation*}
finishes the proof. A reference for this isomorphism is \cite[Prop.~10.1.3]{Monod}; here again, that reference assumes $G$ second countable but the elementary proof does not need this assumption, noting that all the uncountability resides in the \emph{discrete} set $G/G_1$ and thus does not interfere with measure-theoretical constructions.
\end{proof}

Turning to cup products, we recall the definitions. Given inhomogeneous cocycles $f\in\ell^\infty(G^n)$ and $f'\in\ell^\infty(G^{n'})$, the cup product is defined by the $n+n'$-cocycle
\begin{equation*}
(f \smallsmile f')(g_1, \ldots, g_{n+n'}) = f(g_1, \ldots, g_{n}) \  f'(g_{n+1}, \ldots, g_{n+n'}).
\end{equation*}
Many authors multiply this with the sign $(-1)^{n n'}$ but this choice of convention does not affect the statements that we prove. Either way, the definition of cup product in bounded cohomology is identical with the definition in ordinary cohomology, see e.g. \cite[V\S3]{Brown_coho}. In particular, the comparison map $\hb^\bullet(G, \RR)\to \hh^\bullet(G, \RR)$ is compatible with cup products.

\medskip
We now prove a stronger version of Theorem~\ref{thm:cup}:

\begin{thm}\label{thm:cup2}
For every $d\in \NN$ there are classes $\omega_1, \ldots, \omega_d \in \hb^2(F_2, \RR)$ such that, for all $n\geq 1$, the $n$-fold cup products $\omega_1^n, \ldots, \omega_d^n$ form a linearly independent family in $\hb^{2 n}(F_2, \RR)$.
\end{thm}

\begin{proof}[Proof of Theorem~\ref{thm:cup2}]
We first ignore $F_2$ and suppose that we have a group $Q$ with a class $\omega\in \hb^2(Q, \RR)$ such that $\omega^n$ is non-zero in $\hb^{2 n}(Q, \RR)$ for all $n\geq 1$. Define $\omega_i$ in $\hb^2(Q^d, \RR)$ be pulling back $\omega$ through the $i$th factor in $Q^d$. Then the naturality of the cup product implies that the family $\omega_i^n$ is linearly independent in $\hb^{2 n}(Q^d, \RR)$.

If now moreover we have an epimorphism $F_2\to Q^d$, then Theorem~\ref{thm:split} together with the naturality of cup products will yield the statement of Theorem~\ref{thm:cup2}.

In order to finish the proof, we will show that Thompson's simple group $T$ enjoys all the properties required for the group $Q$ above. For an introduction to $T$, we refer to \cite{Cannon-Floyd-Parry}. The existence of a class $\omega$ (the Euler class) with $\omega^n$ non-zero in $\hb^{2 n}(T, \RR)$ for all $n\geq 1$ was already recorded in \cite[Prop.~1.8.1]{Burger-Monod3}. It therefore only remains to prove that $T^d$ can be generated by two elements.

Let $a_1, \ldots, a_d\in T$ be torsion elements of pairwise distinct prime order; these exist because $T$ contains elements of any order, see e.g. \cite[Lem.~5.6(v)]{Cannon-Floyd-Parry}. By \cite[Cor.~2]{Bleak-Skipper}, there are elements $b_1, \ldots, b_n\in T$ such that each pair $\{a_i, b_i\}$ generates $T$. We claim that the two elements $a=(a_1, \ldots, a_d)$ and $b=(b_1, \ldots, b_d)$ generate $T^d$. 

Indeed, without loss of generality it suffices to show that the group $\langle a, b\rangle$ generated by $\{a, b\}$ contains the first factor $T\times\{(e, \ldots, e)\}$ in the product $T^d$. Let $q$ be the product of the orders of all $a_i$ with $i>1$; then $a^q=(a_1^q, e, \ldots, e)$ is non-trivial. Thus $\langle a, b\rangle$ intersects $T\times\{(e, \ldots, e)\}$ non-trivially; this intersection is a normal subgroup because $\langle a, b\rangle$ projects onto $T\times\{(e, \ldots, e)\}$ since $\{a_1, b_1\}$ generates $T$. Since $T$ is a simple group, this intersection is all of $T\times\{(e, \ldots, e)\}$, as desired.
\end{proof}

\begin{rem}
It is readily verified that the deflation map of Theorem~\ref{thm:split-V} is also compatible with cup products (taking $V=\RR$). Therefore, the inflation map is also split injective in the category of algebras.
\end{rem}

\section*{Statement about AI use.}%%%%%%%%%%%%%%%%%%%%%%%%%%%%%%%%%%%%%%%%%%%%%%%%%%%%%%%%%%%%%%%%%%
OpenAI's Astra 6.3 was instrumental in obtaining the key method of averaging with means over cosets. The formulation presented here, the remaining arguments and the writing are by the authors. AI was furthermore used for reference search.

%===========================bibliography===================================

\bibliographystyle{amsalpha-nobysame}
\bibliography{dimension.bib}

\end{document}